\documentclass[11pt,a4paper]{article}
\usepackage[T1]{fontenc}
\usepackage{lmodern}
\usepackage[a4paper,textwidth=150mm,textheight=245mm,centering]{geometry}
\usepackage{amsmath,amssymb,amsthm,mathtools}
\usepackage{microtype}

\usepackage{tikz}
\usetikzlibrary{arrows.meta,positioning,fit,calc}

\usepackage{hyperref}
\hypersetup{
    colorlinks=true,
    linktoc=all,
    linkcolor=red,
    citecolor=blue,
}

\newtheorem{theorem}{Theorem}[section]
\newtheorem{corollary}[theorem]{Corollary}
\newtheorem{lemma}[theorem]{Lemma}

\newtheorem{claim}{Claim}
\newtheorem{conjecture}[theorem]{Conjecture}
\newtheorem{problem}[theorem]{Problem}

\newcommand{\E}{\mathbb E}
\newcommand{\Prob}{\mathbb P}
\newcommand{\calQ}{\mathcal Q}
\numberwithin{equation}{section}
\allowdisplaybreaks[1]

\begin{document}
\title{Ramsey numbers of degenerate graphs: a single-exponential bound\footnote{Center for Discrete Mathematics, Fuzhou University, Fujian, 350108, China. 
Emails: chenwenfj@163.com, linqizhong@fzu.edu.cn. Research supported by National Key R\&D Program of China (Grant No. 2023YFA1010202) and the NSFC (No.~12571361). }}

\author{
Wen Chen, \;\; Qizhong Lin
}
\date{}
\maketitle
\vspace{-2em}

\begin{abstract}
Burr and Erd\H{o}s conjectured that for every \(d\) there is a
constant \(c_d\) such that every \(d\)-degenerate graph \(H\) on
\(n\) vertices satisfies \(r(H)\leq c_d n\). Lee proved the
conjecture and asked how the least such \(c_d\) grows with \(d\).
His proof gives \(c_d\leq 2^{2^{O(d)}}\), while an earlier
conjecture of Sudakov predicts that \(c_d\leq 2^{O(d)}\), which
would match the known lower bound up to a constant factor in the
exponent.

We prove that every \(d\)-degenerate \(q\)-colourable graph \(H\)
on \(n\) vertices satisfies \(r(H)\leq 2^{O(dq)}n\). 
Since every \(d\)-degenerate graph is \((d+1)\)-colourable, it follows
that \(c_d\leq 2^{O(d^2)}\). Thus the double-exponential upper bound
on \(c_d\) in Lee's proof can be replaced by a single-exponential bound.
\end{abstract}

\section{Introduction}

Ramsey theory studies the emergence of unavoidable structure in
sufficiently large systems. In its classical graph-theoretic form,
Ramsey's theorem asserts that every two-colouring of the edges of a
sufficiently large complete graph $K_N$ contains a monochromatic copy of
any prescribed graph. For a graph $H$, the Ramsey number $r(H)$ is
the minimum $N$ for which this conclusion holds.
A central problem is to understand how the structure of $H$
determines the size of $r(H)$.

For complete graphs, the classical bounds of Erd\H{o}s~\cite{E1947}
and Erd\H{o}s and Szekeres~\cite{ES} give
\(2^{n/2}\leq r(K_n)\leq 4^n\). Spencer~\cite{Spencer1975}
improved the lower bound to
\((\frac{\sqrt{2}}{e}-o(1))n2^{n/2}\).
Following improvements to the upper bound by Thomason~\cite{T1988},
Conlon~\cite{Conlon2009}, and Sah~\cite{Sah2023},
Campos, Griffiths, Morris, and Sahasrabudhe~\cite{CGMS}
proved that \(r(K_n)\leq(4-\varepsilon)^n\) for some absolute
\(\varepsilon>0\), and Balister et al.~\cite{BBCGHMST} provided a shorter proof
with an exponential improvement. For subsequent refinements, see~\cite{GNNW,LuWang,ZBS}.

In 1973, Burr and Erd\H{o}s~\cite{BE} initiated the systematic
study of Ramsey numbers of sparse graphs, asking which sparsity
conditions guarantee linear growth in the number of vertices.
A graph is $d$-degenerate if every nonempty subgraph has
a vertex of degree at most $d$. Degeneracy is a natural measure of graph sparsity: 
it controls the density of every subgraph while allowing vertices of arbitrarily large degree. 
In particular, every \(d\)-degenerate graph is
\((d+1)\)-colourable, since repeatedly deleting a vertex of
degree at most \(d\) and colouring greedily in the reverse
order uses at most \(d+1\) colours, i.e., the vertex set can be partitioned into at most
$d+1$ independent sets.
Burr and Erd\H{o}s conjectured that for every
positive integer $d$, there exists a constant $c_d$
such that every $d$-degenerate graph $H$ on $n$ vertices
satisfies
\[
 r(H)\leq c_d n.
\]
Thus, in contrast to the exponential growth for complete graphs, 
the conjecture predicts linear growth in the number of vertices, 
with a coefficient depending only on the degeneracy.

An important early case was established by Chv\'atal,
R\"odl, Szemer\'edi, and Trotter~\cite{CRST}, who used
the regularity lemma to prove a linear bound for graphs
of bounded maximum degree $\Delta$. Quantitative improvements
were later obtained by Eaton~\cite{Eaton} and by
Graham, R\"odl, and Ruci\'nski~\cite{GRRgeneral,GRR}.
Fox and Sudakov~\cite{FSdensity} then established
$r(H)\leq 2^{O(q\Delta)}n$ for $q$-colourable graphs. For bipartite graphs, Conlon~\cite{ConlonBipartite}
and, independently, Fox and Sudakov~\cite{FSdensity}
proved the bound $r(H)\leq 2^{O(\Delta)}n$.
Conlon, Fox, and Sudakov~\cite{CFS} then obtained the general bound
$r(H)\leq 2^{O(\Delta\log\Delta)}n$ for graphs of maximum
degree $\Delta\geq2$.
In a recent breakthrough, Dragani\'c and Sudakov~\cite{DS} removed the logarithmic factor in the exponent, proving
$r(H)\leq 2^{O(\Delta)}n$, and resolved several other classical problems
on sparse graphs.
In the other direction, Graham, R\"odl, and Ruci\'nski~\cite{GRR}
constructed bipartite graphs $H$ on $n$ vertices with maximum
degree $\Delta$ such that
\begin{equation}\label{lower-bd}
 r(H)\geq 2^{\Omega(\Delta)}n.
\end{equation}
Thus the general upper bound is optimal up to a constant factor in the
exponent.

The linear bound has been extended to several classes of graphs with
unbounded maximum degree. Chen and Schelp~\cite{ChenSchelp}
proved it for graphs of bounded arrangeability, a condition
strictly between bounded maximum degree and bounded degeneracy.
For essential subdivisions, Alon~\cite{AlonSubdivision}
proved a linear bound, which was later sharpened by
Li, Rousseau, and \v{S}olt\'es~\cite{LRS}.
Fox and Sudakov~\cite{FSremarks} obtained a linear bound
for sparse random graphs, and Lee~\cite{LeeBandwidth}
proved one for graphs of bounded degeneracy and small bandwidth.

For general $d$-degenerate graphs, the approach to proving a linear bound was different. Kostochka
and R\"odl~\cite{KR} established the first polynomial
upper bound, proving that $r(H)\leq C_d n^2$ for every
$d$-degenerate graph $H$ on $n$ vertices, where $C_d$
depends only on $d$. Kostochka and Sudakov~\cite{KS}
then developed a framework for embedding degenerate
graphs using dependent random choice and obtained
the nearly linear bound
\[
 r(H)\leq 2^{C_d(\log n)^{2d/(2d+1)}}n.
\]
Fox and Sudakov refined this approach in two further
steps. They proved $r(H)\leq 2^{C_d\sqrt{\log n}}n$ for bipartite
$d$-degenerate graphs~\cite{FSdensity}, and then extended
this bound to all $d$-degenerate graphs~\cite{FSremarks}.
The constants $C_d$ may differ between bounds.
These estimates approached linear growth, but still
contained a factor depending on $n$ beyond the linear term.

In a breakthrough, Lee~\cite{Lee} finally settled the Burr--Erd\H{o}s conjecture by combining dependent random choice with a random embedding argument; see the survey~\cite{FSdrc} for an overview of dependent random choice.
A key feature
of his approach is to control moments of a defect
function measuring the shortage of common neighbours.
This control allows the random embedding to succeed
while retaining a bound linear in $n$.
More precisely, Lee established the following result.

\begin{theorem}[Lee~\cite{Lee}]\label{thm:lee-bound}
There is an absolute constant $c$ such that every $d$-degenerate
$q$-colourable graph $H$ on $n\geq 2^{d^2 2^{cq}}$ vertices satisfies
\[
 r(H)\leq 2^{d2^{cq}}n.
\]
\end{theorem}

When $q$ is fixed, the theorem already gives a
single-exponential bound: e.g., for bipartite graphs ($q=2$) it yields
$r(H)\leq 2^{O(d)}n$ for $n\geq 2^{O(d^2)}$. However, for general degenerate graphs, the coefficient obtained in
Theorem~\ref{thm:lee-bound} is of double-exponential form $2^{2^{O(d)}}$, as one may take $q=d+1$ for general $d$-degenerate graphs.
Since every graph of maximum degree at most \(d\) is \(d\)-degenerate,
the constructions in~\eqref{lower-bd}, with \(\Delta=d\), give
\(c_d\geq 2^{\Omega(d)}\). This leaves a gap between the exponential
lower bound and Lee's double-exponential upper bound. In particular, Lee posed the following problem.

\begin{problem}[Lee~\cite{Lee}]
\label{prob:lee}
What is the correct growth rate, as a function of $d$, of the
coefficient $c_d$ in $r(H)\leq c_d n$ for $d$-degenerate graphs?
\end{problem}

A related question of Erd\H{o}s and Graham~\cite{EG} asks whether, among graphs with a
prescribed number of edges and no isolated vertices, the complete
graph \(K_t\) maximizes the Ramsey number whenever the number of edges is
of the form \(\binom{t}{2}\). Erd\H{o}s~\cite{E1984}
later conjectured that every graph \(H\) with \(m\) edges and no
isolated vertices satisfies \(r(H)\leq 2^{O(\sqrt m)}\), which is
sharp up to a constant factor in the exponent by the example of
complete graphs. Alon, Krivelevich, and Sudakov~\cite{AKS} proved
this bound for bipartite graphs, and Sudakov~\cite{Sudakov} resolved
Erd\H{o}s' conjecture completely by showing the general bound \(r(H)\leq 2^{250\sqrt m}\). In the same paper,
Sudakov suggested the following strengthening of the Burr--Erd\H{o}s
conjecture.

\begin{conjecture}[Sudakov~\cite{Sudakov}]
\label{conj:sudakov}
There is an absolute constant \(C\) such that, for all integers
\(d,n\geq1\), every \(d\)-degenerate graph \(H\) on \(n\) vertices
satisfies
\[
 r(H)\leq 2^{Cd}n.
\]
\end{conjecture}

This conjecture would be optimal up to a constant
factor in the exponent. It would also imply the
bound $r(H)\leq 2^{O(\sqrt m)}$ for graphs with $m$
edges and no isolated vertices, since such graphs
have degeneracy at most $\sqrt{2m}$ and at most $2m$
vertices.

In this paper we improve Lee's double-exponential bound to one
with polynomial exponent in $d$. 
More generally, we replace the exponential dependence on $q$ in Theorem~\ref{thm:lee-bound}
by a linear one, making substantial progress on Problem~\ref{prob:lee}
and towards Conjecture~\ref{conj:sudakov}.

\begin{theorem}\label{thm:main}
There is an absolute constant $C$ such that the following holds.
Let $d,q,n$ be integers with $d\geq1$, $q\geq2$, and $n\geq1$.
Every $d$-degenerate $q$-colourable graph $H$ on $n$ vertices
satisfies
\[
 r(H)\leq 2^{Cdq}n.
\]
\end{theorem}

For comparison, Fox and Sudakov~\cite{FSdensity} proved the bound
\(2^{4q\Delta}n\) for \(q\)-colourable graphs of maximum degree
\(\Delta\). Theorem~\ref{thm:main} gives the same form of bound
in terms of degeneracy, allowing arbitrarily large maximum degree.
Taking \(q=d+1\) yields the following result.

\begin{corollary}\label{cor:degenerate}
There is an absolute constant $C$ such that, for all
integers $d,n\geq1$, every $d$-degenerate graph $H$
on $n$ vertices satisfies
\[
 r(H)\leq 2^{Cd^2}n.
\]
\end{corollary}

The corollary reduces the dependence of the linear coefficient
on $d$ from double-exponential to single-exponential, bringing
the upper bound in Problem~\ref{prob:lee} down to $2^{O(d^2)}$. 
In their concluding remarks, Dragani\'c and Sudakov \cite{DS}
stated that their result, combined with Lee's embedding technique, also
yields $r(H)\leq 2^{O(d^2)}n$ for every $d$-degenerate graph $H$ on $n$ vertices
when $n$ is sufficiently large.\footnote{We submitted our manuscript for publication on 30 November 2026 and, in light of the journal's anonymous review process, did not immediately post a preprint on arXiv.}
The remaining gap towards Conjecture~\ref{conj:sudakov}
is between the quadratic dependence on $d$ in our exponent
and the conjectured linear dependence.

Our proof builds on Lee's random embedding argument. We construct
the \(q\) host sets simultaneously from a single random monochromatic
clique. We first choose its order so that deleting one block of
vertices changes the clique density by a controlled factor. The
common neighbourhood of the remaining blocks then gives the host set
for the deleted block. This choice keeps the exponent linear in \(q\)
while controlling the defect towards every host set. A random
labelling yields disjoint subsets that retain the moment bounds
needed for the embedding.

The remainder of the paper is organized as follows.
Section~\ref{sec:preliminaries} contains the preliminaries.
Section~\ref{sec:main-proof} proves Theorem~\ref{thm:main}.
Throughout the paper, we omit floor and ceiling signs
whenever they do not affect the argument.
All logarithms are to base $2$.
When discussing membership, inclusion, or intersection, we identify a
vertex tuple with the set of its entries.

\section{Preliminaries}\label{sec:preliminaries}

We begin with some notation. For an integer \(m\ge1\), let
\([m]=\{1,\ldots,m\}\). For a graph \(G\) and a set \(U\subseteq V(G)\), let
\(G[U]\) be the subgraph of \(G\) induced by \(U\), let \(\deg_G(v)\)
be the degree of \(v\) in \(G\), and let \(e(G)\) be the number of
edges of \(G\).
For a set \(A\) and an integer \(k\ge0\), let \(A^k\) be the set of
ordered \(k\)-tuples of vertices of \(A\), repetitions allowed. For
sets \(A_1,\ldots,A_\ell\), let \(\prod_{a=1}^{\ell}A_a\) be the set
of ordered \(\ell\)-tuples \((v_1,\ldots,v_\ell)\) with
\(v_a\in A_a\); for \(\ell=0\), this product is the singleton
consisting of the empty tuple. In particular,
\(A^k\) is the case \(A_1=\cdots=A_k=A\).

For an ordered tuple \(Q\) of vertices (with repetitions allowed) and
a vertex set \(A\subseteq V(G)\), let \(N_G(Q;A)\) denote the common
neighbourhood of \(Q\) in \(A\), with the convention that
\(N_G(\emptyset;A)=A\), where \(\emptyset\) denotes the empty tuple.
We omit the subscript \(G\) when the graph is clear.

Following Lee~\cite{Lee}, for $\theta>0$ we define the \emph{defect}
of a tuple $Q$ into a set $A$ by
\[
 \omega_\theta(Q;A)=
 \begin{cases}
  0,& |N(Q;A)|\geq\theta,\\
  \theta/|N(Q;A)|,& 0<|N(Q;A)|<\theta,\\
  +\infty,& |N(Q;A)|=0.
 \end{cases}
\]
For a nonempty finite family $\calQ$ of tuples and a positive integer
$s$, write
\[
 \mu_{s,\theta}(\calQ;A)
   =\frac{1}{|\calQ|}\sum_{Q\in\calQ}\omega_\theta(Q;A)^s.
\]
This is the \emph{average $s$-th power of the defect} of $\calQ$ into $A$;
taking the $s$-th power penalizes tuples with large defect, and the
resulting moment bounds will later control the probability that the
random embedding encounters a tuple with too few common neighbours.

If \(Q\subseteq Q'\) and
\(A'\subseteq A\), then \(N(Q';A')\subseteq N(Q;A)\). Hence, for
\(0<\theta\leq\theta'\),
\[
 \omega_\theta(Q;A)\leq\omega_{\theta'}(Q';A').
\]
Moreover, every positive finite defect exceeds one. Thus, for a
fixed family \(\calQ\), averaging term by term gives
\[
 \mu_{s,\theta}(\calQ;A)
 \leq \mu_{s',\theta'}(\calQ;A')
 \qquad
 (1\leq s\leq s',\quad 0<\theta\leq\theta',\quad A'\subseteq A).
\]
For a fixed family \(\calQ\), the moment \(\mu_{s,\theta}(\calQ;A)\)
also cannot increase when \(\theta\) is decreased or \(A\) is enlarged.

For sets $A_1,\ldots,A_q$, which need not be disjoint, write
\[A_{-i}=\bigcup_{j\neq i}A_j.\] 

In Lee's embedding scheme, the later neighbours of a vertex may
belong to several colour classes. Their images must therefore have
enough common neighbours in the host set assigned to that vertex.
Lee~\cite{Lee} used successive applications of dependent random
choice to find large host sets with the required defect estimates.

In contrast, we construct all \(q\) host sets \(A_1,\ldots,A_q\) simultaneously
from a single random monochromatic clique. For each \(i\), this
gives a large set \(A_i\) while keeping the average \(s\)-th power
of the defect into \(A_i\) small over \(A_{-i}^k\), even though the
entries of a tuple may lie in several different host sets. This
simultaneous construction is what allows the exponent in our Ramsey
bound to depend only linearly on \(q\).

We now state the lemma which is the main new ingredient in our proof. 

\begin{lemma}\label{lem:simultaneous}
Let $q,k,s,t$ be positive integers with $q\geq2$ and $t\geq s$,
and put $b=k+t$. Suppose that $N\geq2\cdot4^{2qb}$ and
$0<\xi\leq2^{-20qb}$. Then, in every red--blue edge colouring of $K_N$,
the red graph or the blue graph contains vertex subsets
$A_1,\ldots,A_q$ satisfying
\[
 |A_i|\geq\xi N
 \quad\text{and}\quad
 \mu_{s,\xi^2N}(A_{-i}^k;A_i)\leq\xi^t
 \qquad\text{for all }i\in[q].
\]
\end{lemma}

\begin{proof}
Let $M=2qb$ and $R_0=4^M$. Since $r(K_M)\leq R_0$~\cite{ES},
every $R_0$-vertex set contains a monochromatic $M$-clique.
Each such clique lies in exactly $\binom{N-M}{R_0-M}$
$R_0$-vertex sets, so there are at least
$\binom N{R_0}/\binom{N-M}{R_0-M}=\binom NM/\binom{R_0}M$
monochromatic $M$-cliques. Choose a colour containing at least
half of these cliques, and let $G$ be the graph consisting of its edges.

For $0\leq \ell\leq M$, let $\Omega_\ell$ be the family of ordered
$\ell$-tuples of distinct vertices spanning a clique in $G$, and set
$p_\ell=|\Omega_\ell|/N^\ell$. Since $N\geq2R_0\geq2M$ and $M\geq8$,
\[
 p_M
 \geq \frac{M!}{N^M}\cdot \frac12\frac{\binom NM}{\binom{R_0}M}
 \geq \frac{1}{2^{M+1}R_0^M}
 =2^{-2M^2-M-1}\geq2^{-3M^2}=2^{-12q^2b^2}.
\]
Here the factor \(1/2\) comes from selecting the majority colour,
and the factor \(M!\) accounts for the ordered tuples spanning a
fixed \(M\)-clique; moreover, \(M!\binom NM\ge(N/2)^M\)
and \(\binom{R_0}M\le R_0^M\). 
Since $0<p_\ell\leq1$ for $0\leq \ell\leq M$ and $M=2qb$, we have
\[
 \prod_{h=q+1}^{2q}\frac{p_{hb}}{p_{(h-1)b}}
   =\frac{p_M}{p_{qb}}
   \geq p_M\geq2^{-12q^2b^2}.
\]
Since this product has $q$ factors, we may fix $m=hb$ for some
$h\in\{q+1,\ldots,2q\}$ such that
\begin{equation*}
 \beta:=\frac{p_{m-b}}{p_m}\leq2^{12qb^2}.
\end{equation*}

Choose \(S\) uniformly at random from \(\Omega_m\) and write
\(S=(X_1,\ldots,X_q,Y),\)
where \(X_1,\ldots,X_q\) are consecutive blocks of length \(b\)
and \(Y\) is the remaining block.
For $i\in[q]$, let $S^{(-i)}$ be
obtained from $S$ by deleting $X_i$, and set $A_i=N_G(S^{(-i)};V(G))$.

Fix $i\in[q]$. We estimate the probability $\Prob(|A_i|<\xi N)$ by counting
the tuples $S\in\Omega_m$ with $|A_i|<\xi N$.
Since $S\in\Omega_m$ spans a clique, $A_i$ contains every vertex of $X_i$.
 Thus, if $|A_i|<\xi N$, there are at most
$|A_i|^b\leq(\xi N)^b$ choices of $X_i$.
There are at most $|\Omega_{m-b}|$ choices for $S^{(-i)}$.
Since $S$ is uniform on $\Omega_m$, it follows that
\begin{align*}
 \Prob(|A_i|<\xi N)
 &=\frac{|\{S\in\Omega_m:|A_i|<\xi N\}|}{|\Omega_m|}
 \leq\frac{|\Omega_{m-b}|(\xi N)^b}{|\Omega_m|}
 =\frac{p_{m-b}N^{m-b}(\xi N)^b}{p_mN^m}
 =\beta\xi^b.
\end{align*}
By the union bound, the probability that $|A_i|<\xi N$
for some $i\in[q]$ is at most $q\beta\xi^b$.

Put \(\theta=\xi^2N\) and
\(Z_i(S)=\sum_{Q\in A_{-i}^k}\omega_\theta(Q;A_i)^s\).
Fix \(i\) and \(S^{(-i)}\in\Omega_{m-b}\). This fixes \(A_i\),
whereas \(A_{-i}\) may depend on the choice of \(X_i\).
For \(Q\in V(G)^k\), let \(\mathcal X_i(S^{(-i)},Q)\) be the set
of ordered blocks \(X_i\) whose insertion in the \(i\)th position
gives an \(S\in\Omega_m\) for which \(Q\in A_{-i}^k\).
Counting the pairs \((S,Q)\) first by \(S^{(-i)}\) and then by \(Q\)
gives
\begin{equation}\label{eq:Zi-expansion}
 \E[Z_i(S)]
 =\frac{1}{|\Omega_m|}
   \sum_{S^{(-i)}\in\Omega_{m-b}}\sum_{Q\in V(G)^k}
   \sum_{X_i\in\mathcal X_i(S^{(-i)},Q)}
      \omega_\theta(Q;A_i)^s.
\end{equation}

With $S^{(-i)}$ and $Q$ fixed, every $X_i\in\mathcal X_i(S^{(-i)},Q)$
has all its vertices in $N_G(Q;A_i)$.
Indeed, since $S$ spans a clique, every vertex of $X_i$ lies in $A_i$.
Each vertex $v\in Q$ belongs to some $A_j$ with $j\neq i$.
Deleting the $j$th block from $S$ leaves $X_i$
in the remaining tuple, so the definition of $A_j$ implies that $v$
is adjacent to every vertex of $X_i$.
Hence there are at most $|N_G(Q;A_i)|^b$ choices for $X_i$.

We now bound the inner sum. If $N_G(Q;A_i)$ is empty, there is no
admissible $X_i$; if $|N_G(Q;A_i)|\geq\theta$, the defect is zero.
In either case, the inner sum is zero.
Otherwise, $0<|N_G(Q;A_i)|<\theta$.
Since $A_i=N_G(S^{(-i)};V(G))$ depends only on $S^{(-i)}$,
the summand $\omega_\theta(Q;A_i)^s$ is independent of $X_i$.
Hence
\begin{align*}
 \sum_{X_i\in\mathcal X_i(S^{(-i)},Q)}
       \omega_\theta(Q;A_i)^s
 &\quad=|\mathcal X_i(S^{(-i)},Q)|
       \left(\frac{\theta}{|N_G(Q;A_i)|}\right)^s\\
 &\quad\leq |N_G(Q;A_i)|^b\left(\frac{\theta}{|N_G(Q;A_i)|}\right)^s
 \leq\theta^b.
\end{align*}
Here we used $b\geq s$ and $|N_G(Q;A_i)|<\theta$.
Thus the inner sum in~\eqref{eq:Zi-expansion} is always at most
$\theta^b$. Summing over $S^{(-i)}\in\Omega_{m-b}$ and $Q\in V(G)^k$
gives
\begin{equation}\label{eq:defect-sum}
 \begin{aligned}
 \E[Z_i(S)]
 &\leq\frac{|\Omega_{m-b}|N^k\theta^b}{|\Omega_m|}
 =\frac{p_{m-b}N^{m-b+k}\theta^b}{p_mN^m}
 =\beta N^k\xi^{2b}.
 \end{aligned}
\end{equation}
By Markov's inequality and~\eqref{eq:defect-sum}, for each $i\in[q]$,
\[
 \Prob\bigl(Z_i(S)>\xi^{k+t}N^k\bigr)
 \leq\frac{\E[Z_i(S)]}{\xi^{k+t}N^k}
 \leq\beta\xi^{2b-k-t}=\beta\xi^b.
\]
Together with the earlier size estimate, the union bound shows that
the probability that $|A_i|<\xi N$ or $Z_i(S)>\xi^{k+t}N^k$
for some $i\in[q]$ is at most
\[
 q\beta\xi^b+ q\beta\xi^b
 \leq2q\,2^{12qb^2-20qb^2}
 =2q\,2^{-8qb^2}<1.
\]
Here we used $\beta\leq2^{12qb^2}$, $\xi\leq2^{-20qb}$,
$q\geq2$ and $b\geq2$.
We may therefore choose $S$ so that $|A_i|\geq\xi N$ and
$Z_i(S)\leq\xi^{k+t}N^k$ for every $i\in[q]$.
Since $q\geq2$, we also have $|A_{-i}|\geq\xi N$ for every $i$.
For this choice of \(S\),
\[
 \mu_{s,\theta}(A_{-i}^k;A_i)
 =\frac{Z_i(S)}{|A_{-i}|^k}
 \leq\frac{\xi^{k+t}N^k}{(\xi N)^k}=\xi^t,
\]
completing the proof.
\end{proof}

\section{Proof of Theorem \ref{thm:main}}\label{sec:main-proof}

We first state Lee's embedding theorem for a general ordered partition into independent sets.

Let \(H\) be a nonempty graph with an ordered partition
\(P_1,\ldots,P_K\) into independent sets, some of which may be empty.
The \emph{later neighbours} of a vertex in \(P_i\) are its neighbours
in \(\bigcup_{j>i}P_j\). Assume that every vertex outside \(P_K\)
has exactly \(D\) later neighbours, where \(D\geq1\).
Let \(G\) be a graph with pairwise disjoint nonempty vertex sets
\(V_1,\ldots,V_K\), and let \(\vartheta_1,\ldots,\vartheta_{K-1}\)
be positive integers.

For \(x\in P_i\) with \(i<K\), fix an arbitrary ordering
\(x_1,\ldots,x_D\) of its later neighbours, write
\(e_x=(x_1,\ldots,x_D)\), and let \(x_a\in P_{i_a}\) for \(a\in[D]\).
Define
\[
  \calQ_x:=\prod_{a=1}^{D}V_{i_a},
\]
and set
\[
  \mu_s:=\max_{i<K,\,x\in P_i}\mu_{s,\vartheta_i}(\calQ_x;V_i),
  \qquad
  \Lambda:=\max\left\{1,\max_{i<K}
                      \frac{|V_i|}{\vartheta_i}\right\},
\]
with empty maxima interpreted as zero.

Assume now that \(|V_K|\ge |P_K|\). Let \(\psi:V(H)\to V(G)\)
be the random map produced by the following random greedy scheme
from Lee~\cite[Section~4]{Lee}. First choose \(\psi\) on \(P_K\) as a
uniformly random injection into \(V_K\). Then process the parts
\(P_{K-1},\ldots,P_1\) in this order. For each \(i\), order the
vertices of \(P_i\) by nonincreasing values of
\(\omega_{\vartheta_i}(\psi(e_x);V_i)\), breaking ties arbitrarily.
When \(x\in P_i\) is processed, set
\[
  \Gamma_x=N_G(\psi(e_x);V_i),
\]
and let \(R_x\) be obtained from \(\Gamma_x\) by removing the images
of the previously processed vertices of \(P_i\).
Conditioned on all previous choices, choose \(\psi(x)\) uniformly from
\[
 \begin{cases}
  V_i, & \text{if } \Gamma_x=\varnothing,\\
  \Gamma_x, & \text{if } \Gamma_x\neq\varnothing
                   \text{ and } |R_x|<|\Gamma_x|/2,\\
  R_x, & \text{if } \Gamma_x\neq\varnothing
                   \text{ and } |R_x|\geq|\Gamma_x|/2.
 \end{cases}
\]
Thus \(\psi(P_i)\subseteq V_i\) for all \(i\).

We will use the following probability estimate of Lee for this
random greedy embedding scheme.

\begin{theorem}[{Lee \cite[Theorem~4.2]{Lee}}]\label{thm:lee-embedding}
If $|V_K|\geq2|P_K|$ and $\vartheta_i\geq2|P_i|$ for all
$i\in[K-1]$, then the probability that $\psi$ does not induce
an embedding of $H$ in $G$ is at most
\[
 2^{2D+2}\Lambda^{2D}\mu_{4D}
       \sum_{i=1}^{K-1}\frac{|P_i|}{\vartheta_i}.
\]
\end{theorem}

In particular, under these hypotheses, if the probability is
less than $1$, then there is an embedding $\phi:H\to G$
such that $\phi(P_i)\subseteq V_i$ for every $i\in[K]$.

\begin{proof}[Proof of Theorem~\ref{thm:main}]
We prove the theorem with \(C=18000\).
We first consider the case \(n\geq2^{10000dq}\) and show that
\[
 r(H)\leq2^{8000dq}n.
\]
Let $H$ be a $d$-degenerate $q$-colourable graph on $n$ vertices,
and fix a proper colouring of $H$ with colours in $[q]$. Set
\[
 D=4d,\qquad \xi=2^{-1000dq},\qquad
 N=\xi^{-8}n=2^{8000dq}n,\qquad \theta=\xi^2N.
\]
Consider an arbitrary red--blue colouring of $K_N$. 
Apply Lemma~\ref{lem:simultaneous} with $k=4d$, $s=32d$, and $t=44d$,
so that $b=k+t=48d$. Our choices of $\xi$ and $N$ satisfy the
hypotheses of the lemma. Hence there is a colour for which the
corresponding graph $G$ contains sets $A_1,\ldots,A_q$ satisfying
\begin{equation}\label{eq:partition-input}
 |A_j|\geq\xi N,\qquad
 \mu_{32d,\theta}(A_{-j}^D;A_j)\leq\xi^{44d}
 \quad (j\in[q]).
\end{equation}
Define
\[
 L=\lfloor\log n\rfloor+1,\qquad
 p_i=c_L2^{-(i-1)/(80d)},\qquad \pi_i=\frac{p_i}q,
\]
where
\[
 c_L:=\left(\sum_{i=1}^L2^{-(i-1)/(80d)}\right)^{-1}
     =\frac{1-2^{-1/(80d)}}{1-2^{-L/(80d)}}>1-2^{-1/(80d)}.
\]
Then $\sum_{i=1}^L p_i=1$.
Since $c_L\geq1-2^{-1/(80d)}\geq1/(160d)$ and $L-1\leq\log n$,
\begin{equation*}
 \pi_{\min}:=\min_{i\in[L]}\pi_i=\frac{p_L}{q}
 =\frac{c_L}{q}\,2^{-(L-1)/(80d)}
 \geq\frac{1}{160dq}\,2^{-\log n/(80d)}
 =\frac{n^{-1/(80d)}}{160dq}.
\end{equation*}
In particular,
$\pi_i\theta/4\geq\xi^{-6}n^{1-1/(80d)}/(640dq)\geq2$.
Set $\vartheta_i=\lfloor\pi_i\theta/4\rfloor$. Then
\begin{equation*}
 \frac{\pi_i\theta}{8}\leq\vartheta_i\leq\frac{\pi_i\theta}{4}.
\end{equation*}

To apply Theorem~\ref{thm:lee-embedding}, we need pairwise disjoint
subsets of the $A_j$ with suitable sizes and small defect moments.
The following claim selects these subsets simultaneously and controls
the defect moment for every product of at most \(D\) source sets.

\begin{claim}\label{clm:partition}
There are pairwise disjoint nonempty sets $V_j^{(i)}\subseteq A_j$ such that, for every $(i,j)\in[L]\times[q]$,
\begin{equation}\label{eq:partition-sizes}
 \frac{\pi_i|A_j|}{2}\leq |V_j^{(i)}|\leq2\pi_i|A_j|,
\end{equation}
and, for every $0\leq\ell\leq D$ and every choice of
$(i_1,j_1),\ldots,(i_\ell,j_\ell)\in[L]\times[q]$
with $j_a\neq j$ for all $a\in[\ell]$,
\begin{equation*}
 \mu_{16d,\vartheta_i}
 \left(\prod_{a=1}^{\ell}V_{j_a}^{(i_a)};V_j^{(i)}\right)
 \leq\xi^{16d}.
\end{equation*}
\end{claim}

Fix the sets given by Claim~\ref{clm:partition}. Starting with $U_1=V(H)$,
define, for $i\in[L]$,
\[
 U_{i+1}=\{v\in U_i:\deg_{H[U_i]}(v)\geq4d\},
 \qquad W^{(i)}=U_i\setminus U_{i+1}.
\]
Since $e(H[U_i])\leq d|U_i|$,
\[
 4d|U_{i+1}|\leq\sum_{v\in U_{i+1}}\deg_{H[U_i]}(v)
 \leq\sum_{v\in U_i}\deg_{H[U_i]}(v)
 \leq2d|U_i|.
\]
Thus $|U_{i+1}|\leq|U_i|/2$, and
$|U_{L+1}|\leq2^{-L}n<1$. In particular, 
the layers \(W^{(i)}\) partition \(V(H)\) and satisfy
\(|W^{(i)}|\leq 2^{-(i-1)}n\). Split each layer by the fixed proper
colouring, writing \(W_j^{(i)}\) for the vertices of colour \(j\)
in \(W^{(i)}\). These refined parts are independent. Order them
lexicographically by \((i,j)\). For \(x\in W_j^{(i)}\), every
neighbour in a later part still belongs to \(U_i\), including any
neighbour in the same layer with a larger colour index. Thus the
number \(\ell(x)\) of later neighbours of \(x\) satisfies
\[
 \ell(x)\leq \deg_{H[U_i]}(x)<4d=D.
\]

Append a final independent part \(W_*\) of size \(D\), and form
\(H^+\) by joining each \(x\in V(H)\) to \(D-\ell(x)\) distinct
vertices of \(W_*\). In \(H^+\) each such \(x\) has exactly \(D\)
later neighbours. Form \(G^+\) by adjoining an independent set
\(V_*\) of size \(2D\) complete to \(V(G)\).

We apply Theorem~\ref{thm:lee-embedding} to \(H^+\) and \(G^+\)
with \(K=Lq+1\). The first \(K-1\) parts are the independent sets
\(W_j^{(i)}\) in lexicographic order, each with host set
\(V_j^{(i)}\) and threshold \(\vartheta_i\). The final part is
\(P_K=W_*\), with host set \(V_K=V_*\). Thus the embedding starts
with \(W_*\) and proceeds through the \(W_j^{(i)}\) in reverse
lexicographic order. Since \(|V_*|=2|W_*|\), it remains to
check the thresholds for the refined parts and to estimate the
failure probability.

Since $|V_j^{(i)}|\leq2\pi_i|A_j|\le2\pi_i N$ and
$\vartheta_i\geq\pi_i\theta/8$, in the present setting the
quantity \(\Lambda\) in Theorem~\ref{thm:lee-embedding} satisfies
\[
 \Lambda=\max\left\{1,\max_{i,j}\frac{|V_j^{(i)}|}{\vartheta_i}\right\}
 \leq\frac{16N}{\theta}=16\xi^{-2}.
\]
Using \(\sum_j|W_j^{(i)}|=|W^{(i)}|\leq2^{-(i-1)}n\),
\(c_L\geq1/(160d)\), and \(\vartheta_i\geq p_i\theta/(8q)\), we obtain
\begin{align*}
 \max_{i,j}\frac{|W_j^{(i)}|}{\vartheta_i}
 &\leq\sum_{i=1}^L\sum_{j=1}^q
       \frac{|W_j^{(i)}|}{\vartheta_i}
 \leq\frac{8q}{\xi^2N}
                  \sum_{i=1}^L\frac{|W^{(i)}|}{p_i}\\
 &\leq\frac{1280dq\,n}{\xi^2N}
          \sum_{i=1}^L2^{-(i-1)(1-1/(80d))}
 \leq3840dq\,\xi^6<\frac12.
\end{align*}
Here we used $\sum_{i=1}^L2^{-(i-1)(1-1/(80d))}<3$ and $n/(\xi^2N)=\xi^6$.
Therefore, $\vartheta_i\geq2|W_j^{(i)}|$ for all $(i,j)$.

To estimate \(\mu_{4D}\), fix a refined part \(W_j^{(i)}\) and a
vertex \(x\) in it. Write \(\ell=\ell(x)\) and list the original
later neighbours of \(x\) first in \(e_x\), with
\(x_a\in W_{j_a}^{(i_a)}\) for \(1\leq a\leq\ell\). Properness
gives \(j_a\ne j\), as required by Claim~\ref{clm:partition}.
The remaining coordinates correspond to neighbours in \(W_*\), so
\[
 \mathcal Q_x=
 \Bigl(\prod_{a=1}^{\ell}V_{j_a}^{(i_a)}\Bigr)
 \times V_*^{D-\ell}.
\]
Since the parts are processed in reverse order, the images of all
later neighbours of \(x\) are already fixed when \(x\) is considered.
Write \(\psi(e_x)=(Q,R)\), where
\[
 Q=(\psi(x_1),\ldots,\psi(x_\ell))
   \in \prod_{a=1}^{\ell} V_{j_a}^{(i_a)}
 \qquad\text{and}\qquad
 R\in V_*^{D-\ell}.
\]
Since \(V_*\) is complete to \(V_j^{(i)}\), the common neighbourhood is
\[
 \Gamma_x=N_{G^+}((Q,R);V_j^{(i)})=N_G(Q;V_j^{(i)}).
\]
This identity holds
for every tuple in \(\mathcal Q_x\). In the uniform average defining
the defect moment, each \(Q\) has exactly \(|V_*|^{D-\ell}\)
extensions, all with the same defect, so
\[
  \mu_{16d,\vartheta_i}(\mathcal Q_x;V_j^{(i)})
  =\mu_{16d,\vartheta_i}\Bigl(
     \prod_{a=1}^{\ell}V_{j_a}^{(i_a)};V_j^{(i)}
   \Bigr)
  \leq \xi^{16d},
\]
where the inequality follows from Claim~\ref{clm:partition}.

Taking the maximum of these defect moments over $x\in V(H)$ and using $4D=16d$, we obtain
$\mu_{4D}=\mu_{16d}\leq\xi^{16d}$ for $H^+$ and $G^+$.
Therefore, by Theorem~\ref{thm:lee-embedding}, the failure probability is at most
\begin{align*}
 2^{8d+2}\Lambda^{8d}\mu_{16d}
       \sum_{i,j}\frac{|W_j^{(i)}|}{\vartheta_i}
 \leq2^{8d+2}(16\xi^{-2})^{8d}
                  \xi^{16d}\,3840dq\,\xi^6=3840dq\,2^{40d+2}\xi^6<1.
\end{align*}
Restricting the resulting embedding to $V(H)$ gives a copy of $H$
in $G$, proving that \(r(H)\leq2^{8000dq}n\) whenever
\(n\geq2^{10000dq}\).

If \(n<2^{10000dq}\), add isolated vertices to \(H\) to obtain a
\(d\)-degenerate \(q\)-colourable graph \(H'\) on \(2^{10000dq}\)
vertices. Since \(H\subseteq H'\), the preceding case gives
\[
  r(H)\leq r(H')\leq 2^{8000dq}|V(H')|
  =2^{18000dq}\leq 2^{18000dq}n.
\]
Thus \(C=18000\) suffices.
\end{proof}

We end this section with the proof of Claim~\ref{clm:partition}.

\begin{proof}[Proof of Claim~\ref{clm:partition}]
For each vertex $v\in V(G)$, choose $i\in[L]$ with probability
$p_i$ and $j\in[q]$ uniformly, with all choices independent.
Assign $v$ the label $(i,j)$, which has probability $p_i/q=\pi_i$.
Let $V_j^{(i)}$ consist of the vertices of $A_j$ with label $(i,j)$.
Since each vertex receives only one label, these sets are pairwise disjoint.
We shall use the following elementary estimates:
$d\geq1$, $q\geq2$, $\log(160dq)\leq8dq$, and $\log(1/\xi)=1000dq$.

Fix $j\in[q]$. Since every nonzero defect is at least one,
\eqref{eq:partition-input} gives
\begin{align}\label{eq:weight-sums}
 \sum_{Q\in A_{-j}^D}\omega_\theta(Q;A_j)^{16d}
 \leq\sum_{Q\in A_{-j}^D}\omega_\theta(Q;A_j)^{32d}
 =|A_{-j}|^D\mu_{32d,\theta}(A_{-j}^D;A_j)
 \leq\xi^{44d}N^D.
\end{align}
Fix also $(i_1,j_1),\ldots,(i_D,j_D)\in[L]\times[q]$ with
$j_a\neq j$ for every $a\in[D]$, and set
$\mathcal T=\prod_{a=1}^D A_{j_a}$. Define
\[
 T=\sum_{Q\in\prod_{a=1}^D V_{j_a}^{(i_a)}}\omega_\theta(Q;A_j)^{16d},
 \qquad
 Z=\frac{T}{(\xi N/2)^D\prod_{a=1}^D\pi_{i_a}}.
\]
Let $\mathcal R\subseteq\mathcal T$ consist of the tuples with a
repeated vertex. Choosing two positions with equal entries gives
$|\mathcal R|\leq\binom D2N^{D-1}\leq D^2N^{D-1}$.
By the Cauchy--Schwarz inequality and~\eqref{eq:weight-sums},
\[
\begin{aligned}
 \sum_{Q\in\mathcal R}\omega_\theta(Q;A_j)^{16d}
 \leq|\mathcal R|^{1/2}
       \left(\sum_{Q\in\mathcal R}\omega_\theta(Q;A_j)^{32d}\right)^{1/2}
 &\leq\left(|\mathcal R|
       \sum_{Q\in\mathcal T}\omega_\theta(Q;A_j)^{32d}\right)^{1/2}
 \\&\leq D\xi^{22d}N^{D-1/2}.
\end{aligned}
\]
For $Q\in\mathcal T\setminus\mathcal R$, independence gives
$\Prob(Q\in\prod_a V_{j_a}^{(i_a)})=\prod_a\pi_{i_a}$.
For $Q\in\mathcal R$, we apply
$\Prob(Q\in\prod_a V_{j_a}^{(i_a)})\leq1$. Since $\mathcal T\setminus\mathcal R\subseteq A_{-j}^D$,
\eqref{eq:weight-sums} gives
$\sum_{Q\in\mathcal T\setminus\mathcal R}
\omega_\theta(Q;A_j)^{16d}\leq\xi^{44d}N^D$. Hence
\begin{align*}
 \E Z
 &=\frac{1}{(\xi N/2)^D\prod_{a=1}^D\pi_{i_a}}\displaystyle\sum_{Q\in\mathcal T}
       \omega_\theta(Q;A_j)^{16d}\Prob\!\left(Q\in\prod_{a=1}^D V_{j_a}^{(i_a)}\right)\\
 &\leq\frac{1}
       {(\xi N/2)^D\prod_{a=1}^D\pi_{i_a}}
       \left(\left(\prod_{a=1}^D\pi_{i_a}\right)
       \sum_{Q\in\mathcal T\setminus\mathcal R}\omega_\theta(Q;A_j)^{16d}
       +\sum_{Q\in\mathcal R}\omega_\theta(Q;A_j)^{16d}\right)\\
 &\leq \frac{\xi^{44d}N^D}{(\xi N/2)^D}
       +\frac{D\xi^{22d}N^{D-1/2}}
             {(\xi N/2)^D\prod_{a=1}^D\pi_{i_a}}
 \leq2^{4d}\xi^{40d}
       +\frac{2^{4d}D\xi^{18d}}{\pi_{\min}^{4d}N^{1/2}}
       \\&\leq2^{4d}\xi^{40d}
       +2^{4d}D(160dq)^{4d}\xi^{18d+4}n^{-9/20}
 <\frac{\xi^{16d}}2.
\end{align*}
Here we used $\pi_{\min}\geq n^{-1/(80d)}/(160dq)$,
$N=\xi^{-8}n$ and $\xi=2^{-1000dq}$.

For $Q\in\mathcal T$, let $I_Q$ denote the indicator of the event
$Q\in\prod_{a=1}^D V_{j_a}^{(i_a)}$, thus
\[T=\sum_{Q\in\mathcal T}\omega_\theta(Q;A_j)^{16d}I_Q.\]
For each fixed $Q=(x_1,\ldots,x_D)\in\mathcal T$, at most
$D^2N^{D-1}$ tuples $Q'\in\mathcal T$ share a vertex with $Q$.
Indeed, any such $Q'=(y_1,\ldots,y_D)$ satisfies $y_b=x_a$ for
some $(a,b)\in[D]^2$. For each of the $D^2$ choices of $(a,b)$,
the coordinate $y_b$ is fixed, and each of the remaining $D-1$
coordinates has at most $N$ possible values.

If \(Q\cap Q'=\varnothing\), then \(I_Q\) and \(I_{Q'}\)
are independent and so \(\operatorname{Cov}(I_Q,I_{Q'})=0\). For all other pairs, \(\operatorname{Cov}(I_Q,I_{Q'})\leq1\). Expanding the variance
of \(T\) and applying~\eqref{eq:weight-sums}, we obtain
\begin{align*}
 \operatorname{Var}T
 &=\sum_{Q,Q'\in\mathcal T}
       \omega_\theta(Q;A_j)^{16d}\omega_\theta(Q';A_j)^{16d}
       \operatorname{Cov}(I_Q,I_{Q'})\\
 &\leq\sum_{{Q,Q'\in\mathcal T:\
             Q\cap Q'\neq\varnothing}}
             \omega_\theta(Q;A_j)^{16d}\omega_\theta(Q';A_j)^{16d}\\
 &\leq\frac12\sum_{{Q,Q'\in\mathcal T:\
             Q\cap Q'\neq\varnothing}}
       \left(\omega_\theta(Q;A_j)^{32d}
             +\omega_\theta(Q';A_j)^{32d}\right)\\
 &=\sum_{Q\in\mathcal T}\omega_\theta(Q;A_j)^{32d}
       \bigl|\{Q'\in\mathcal T:Q\cap Q'\neq\varnothing\}\bigr|\\
 &\leq D^2N^{D-1}\sum_{Q\in\mathcal T}\omega_\theta(Q;A_j)^{32d}
 \leq D^2\xi^{44d}N^{2D-1}.
\end{align*}
Consequently, using $\pi_{i_a}\geq\pi_{\min}$ for every $a\in[D]$
and $D=4d$, we obtain
\begin{align*}
 \operatorname{Var}Z
 =\frac{\operatorname{Var}T}
        {(\xi N/2)^{2D}\prod_{a=1}^D\pi_{i_a}^2}
 \leq\frac{D^2\xi^{44d}N^{2D-1}}
           {(\xi N/2)^{2D}\pi_{\min}^{2D}}
   =\frac{2^{8d}D^2\xi^{36d}}{\pi_{\min}^{8d}N}.
\end{align*}
Since $\E Z<\xi^{16d}/2$, Chebyshev's inequality gives
\begin{equation*}
 \Prob(Z>\xi^{16d})
 \leq\frac{4\operatorname{Var}Z}{\xi^{32d}}
 \leq\frac{2^{8d+2}D^2\xi^{4d}}{\pi_{\min}^{8d}N}.
\end{equation*}
There are at most $q(qL)^D$ choices of $j$ and
$(i_1,j_1),\ldots,(i_D,j_D)$. Note that
$D=4d$ and $\xi=2^{-1000dq}$ give
$2^{8d+2}qD^2(160dq)^{12d}\leq(160dq)^{16d}\leq\xi^{-d}$.
Since $qL\pi_{\min}\leq q\sum_i\pi_i=1$,
$\pi_{\min}\geq n^{-1/(80d)}/(160dq)$ and $N=\xi^{-8}n$,
a union bound shows that the probability of failure for at least
one choice is at most
\begin{equation}\label{eq:moment-failure}
\begin{aligned}
 q(qL)^D\cdot\frac{2^{8d+2}D^2\xi^{4d}}{\pi_{\min}^{8d}N}
 \leq \frac{2^{8d+2}qD^2\xi^{4d}}{\pi_{\min}^{12d}N}
 &\leq 2^{8d+2}qD^2(160dq)^{12d}\xi^{4d+8}n^{-17/20}
 \\&\leq \xi^{3d+8}<1/4.
\end{aligned}
\end{equation}

To pass from the target
\(A_j\) to \(V_j^{(i)}\), we now show that every relevant common
neighbourhood retains at least half its expected size.
Since $0<\xi<1$, for every $j\in[q]$ and $Q_0\in A_{-j}^D$,
\eqref{eq:partition-input} gives
\[
\begin{aligned}
 \omega_\theta(Q_0;A_j)^{32d}
 \leq\sum_{Q\in A_{-j}^D}\omega_\theta(Q;A_j)^{32d}
 =|A_{-j}|^D\mu_{32d,\theta}(A_{-j}^D;A_j)
 \leq\xi^{44d}N^D\leq\xi^{32d}N^D.
\end{aligned}
\]
Consequently, $\omega_\theta(Q_0;A_j)
\leq(\xi^{32d}N^D)^{1/(32d)}=\xi N^{1/8}$ for every
$Q_0\in A_{-j}^D$. Since
$\theta=\xi^2N$ and $N\geq\xi^{-8}$, the definition of the defect gives
\[
 |N(Q_0;A_j)|\geq\min\left\{\theta,\frac{\theta}{\xi N^{1/8}}\right\}
 =\min\{\theta,\xi N^{7/8}\}=\xi N^{7/8}.
\]
Both $|V_j^{(i)}|$ and $|N(Q;V_j^{(i)})|$ have binomial distributions.
Their expectations satisfy $\E[|V_j^{(i)}|]=\pi_i|A_j|$ and
$\E[|N(Q;V_j^{(i)})|]=\pi_i|N(Q;A_j)|$.
Thus,
\begin{equation}\label{eq:binomial-mean}
\begin{aligned}
 \min\Bigl\{\E[|V_j^{(i)}|],\E[|N(Q;V_j^{(i)})|]\Bigr\}
 \geq\pi_{\min}\xi N^{7/8}
 \geq\frac{\xi^{-6}}{160dq}n^{7/8-1/(80d)}
 \geq\frac{\xi^{-6}}{160dq}n^{69/80}.
\end{aligned}
\end{equation}
By Chernoff's inequality and~\eqref{eq:binomial-mean},
for each fixed $(i,j)$ and $Q\in A_{-j}^D$,
\[
 \Prob\!\left(\frac{|V_j^{(i)}|}{\pi_i|A_j|}
       \notin[\tfrac12,2]\right)
 \leq 2\exp\!\left(-\frac{\pi_i|A_j|}{12}\right)
 \leq 2\exp\!\left(-\frac{\pi_{\min}\xi N^{7/8}}{12}\right)
\]
and
\[
 \Prob\!\left(\frac{|N(Q;V_j^{(i)})|}{\pi_i|N(Q;A_j)|}
       <\frac12\right)
 \leq \exp\!\left(-\frac{\pi_i|N(Q;A_j)|}{12}\right)
 \leq \exp\!\left(-\frac{\pi_{\min}\xi N^{7/8}}{12}\right).
\]
Note that there are $qL$ variables $|V_j^{(i)}|$ and at most $qLN^D$
variables $|N(Q;V_j^{(i)})|$.
A union bound then shows that the inequalities
\begin{gather}
 \frac{\pi_i|A_j|}{2}\leq |V_j^{(i)}|\leq2\pi_i|A_j|, \qquad  
 |N(Q;V_j^{(i)})|\geq\frac{\pi_i}{2}|N(Q;A_j)|
 \quad (Q\in A_{-j}^D)\label{eq:neighbourhood-inheritance}
\end{gather}
hold simultaneously for all $(i,j)\in[L]\times[q]$, except with probability at most
\begin{equation}\label{eq:partition-failure}
 3qL(N^D+1)\exp\left(-\frac{\pi_{\min}\xi N^{7/8}}{12}\right)
 \leq3\exp\left((\log n)^2-\frac{n^{4/5}}{12}\right)<1/4.
\end{equation}
Here~\eqref{eq:binomial-mean} gives
$\pi_{\min}\xi N^{7/8}\geq n^{4/5}$.
The bound $qL(N^D+1)\leq\exp((\log n)^2)$ follows from $N\leq n^2$
and $\log n\geq10000dq$.

By~\eqref{eq:moment-failure} and~\eqref{eq:partition-failure}, we may
fix a family $(V_j^{(i)})_{(i,j)\in[L]\times[q]}$ such that
\eqref{eq:neighbourhood-inheritance} and all the bounds
$Z\leq\xi^{16d}$ hold simultaneously.
Thus the first assertion of the claim holds.

For $Q\in A_{-j}^D$, if $|N(Q;A_j)|\geq\theta$, then
\eqref{eq:neighbourhood-inheritance} gives
$|N(Q;V_j^{(i)})|\geq\pi_i\theta/2\geq\vartheta_i$,
so both defects are zero. Otherwise, $0<|N(Q;A_j)|<\theta$, and
\eqref{eq:neighbourhood-inheritance} yields
\[
 \omega_{\vartheta_i}(Q;V_j^{(i)})
 \leq\frac{\vartheta_i}{|N(Q;V_j^{(i)})|}
 \leq\frac{2\vartheta_i}{\pi_i|N(Q;A_j)|}
 \leq\frac{\theta}{|N(Q;A_j)|}
 =\omega_\theta(Q;A_j).
\]
Using this inequality together with
$|V_{j_a}^{(i_a)}|\geq\pi_{i_a}|A_{j_a}|/2\geq\pi_{i_a}\xi N/2$
from~\eqref{eq:neighbourhood-inheritance} and~\eqref{eq:partition-input}, and 
\(T=\sum_{Q\in\prod_{a=1}^D V_{j_a}^{(i_a)}}\omega_\theta(Q;A_j)^{16d},\)
 we obtain
\begin{align*}
 \mu_{16d,\vartheta_i}
 \left(\prod_{a=1}^D V_{j_a}^{(i_a)};V_j^{(i)}\right)
 &\leq\frac{T}{\prod_{a=1}^D|V_{j_a}^{(i_a)}|}
 \leq\frac{T}{(\xi N/2)^D\prod_{a=1}^D\pi_{i_a}}
 =Z\leq\xi^{16d}.
\end{align*}

For \(0\leq\ell<D\), fix \((i_*,j_*)\in[L]\times[q]\) with \(j_*\neq j\)
and put \(U=V_{j_*}^{(i_*)}\). By the size bound above, \(U\) is nonempty.
For every \(Q\in\prod_{a=1}^{\ell}V_{j_a}^{(i_a)}\) and
\(R\in U^{D-\ell}\), extending \(Q\) to \((Q,R)\) can only shrink its
common neighbourhood in \(V_j^{(i)}\), so
\[
 \omega_{\vartheta_i}(Q;V_j^{(i)})^{16d}
 \leq \omega_{\vartheta_i}((Q,R);V_j^{(i)})^{16d}.
\]
Since each \(Q\) occurs in exactly \(|U|^{D-\ell}\) pairs \((Q,R)\),
taking the mean over all such pairs and applying the \(D\)-tuple bound yields
\[
 \mu_{16d,\vartheta_i}
 \Bigl(\prod_{a=1}^{\ell}V_{j_a}^{(i_a)};V_j^{(i)}\Bigr)
 \leq
 \mu_{16d,\vartheta_i}
 \Bigl(\Bigl(\prod_{a=1}^{\ell}V_{j_a}^{(i_a)}\Bigr)
       \times U^{D-\ell};V_j^{(i)}\Bigr)
 \leq \xi^{16d}.
\]
This proves the second assertion and completes the proof of the claim.
\end{proof}

\section{Concluding remarks}

For \(n\)-vertex \(d\)-degenerate graphs, our theorem gives
\(r(H)\leq 2^{O(d^2)}n\) in general and \(r(H)\leq 2^{O(d)}n\)
when the chromatic number is bounded. More precisely, retaining
\(q=\chi(H)\) gives the bound \(r(H)\leq 2^{O(dq)}n\), whose
exponent is already \(o(d^2)\) whenever \(q=o(d)\).
Sudakov's conjecture predicts that \(r(H)\leq 2^{O(d)}n\) for all
\(d\)-degenerate graphs. A natural intermediate question is whether
\(r(H)\leq 2^{o(d^2)}n\) holds uniformly over this class.

The same proof gives a multicolour extension. For every \(\ell\geq 2\),
every \(n\)-vertex \(d\)-degenerate \(q\)-colourable graph \(H\)
satisfies
\[
 r_\ell(H)\leq \ell^{O(\ell dq)}n,
\]
where \(r_\ell(H)\) denotes the \(\ell\)-colour Ramsey number of \(H\)
and the implicit constant is absolute. Indeed, using
\(r_\ell(K_M)\leq \ell^{\ell M}\) in
Lemma~\ref{lem:simultaneous} gives a colour class with ordered
\(M\)-clique density at least \(\ell^{-O(\ell M^2)}\).
The density-ratio argument then allows us to take
\(\xi=\ell^{-C'\ell dq}\) for a sufficiently large absolute
constant \(C'\), and the embedding argument proceeds as before.

\section*{Declaration on the use of AI}
In preparing this paper, we observed that the strong dependence of Lee's
linear coefficient on the chromatic number arises from losses in his
iterative host construction. Together with inspiration from earlier work on
sparse Ramsey numbers, including that of Conlon, Fox, and
Sudakov~\cite{CFSHypergraphs}, this observation motivated us to seek a more
direct construction. From this starting point, we used a generative AI tool
to assist in exploring and refining subsequent proof ideas, as well as to
improve the clarity and exposition of the manuscript.
All mathematical arguments were independently verified by the authors, who
take full responsibility for the proofs and results presented in this paper.

\end{document}